\documentclass[11pt]{article}
\usepackage[margin=1in]{geometry}
\usepackage{amsmath,amssymb,amsthm}
\usepackage{booktabs,array}
\usepackage{tikz}
\usepackage{enumitem}
\usepackage[colorlinks=true,linkcolor=blue,citecolor=blue,urlcolor=blue]{hyperref}

\newtheorem{theorem}{Theorem}[section]
\newtheorem{lemma}[theorem]{Lemma}
\newtheorem{proposition}[theorem]{Proposition}
\newtheorem{corollary}[theorem]{Corollary}
\newtheorem{conjecture}[theorem]{Conjecture}
\newtheorem{mainthm}{Theorem}

\theoremstyle{definition}
\newtheorem{definition}[theorem]{Definition}
\newtheorem{example}[theorem]{Example}
\newtheorem{remark}[theorem]{Remark}
\newtheorem{question}[theorem]{Question}

\newcommand{\Sf}{S_\varphi}

\newcommand{\G}{\mathcal{G}}

\title{Vertices of degree three in minimal prime graph complements}
\author{
Thomas Michael Keller\thanks{Department of Mathematics, Texas State University,
601 University Drive, San Marcos, TX 78666, USA. Email: \texttt{keller@txstate.edu}}
}
\date{}

\begin{document}
\maketitle

\begin{abstract}
A minimal prime graph is a connected graph on at least two vertices whose complement is
triangle-free, $3$-colorable, and edge-maximal with respect to these two properties. These are
exactly the prime graphs (Gruenberg--Kegel graphs) of finite solvable groups with the largest possible
number of Frobenius actions among their Sylow subgroups. Minimal prime graph complements have minimum
degree at least $2$, and it was recently shown that a vertex of degree $2$ forces the complement to be
a blow-up of the $5$-cycle of a very special form. In this paper we study minimal prime graph
complements of minimum degree $3$. We show that no comparable rigidity holds: there are infinitely
many twin-free examples. The new phenomenon is the existence of vertices at distance $3$ from a vertex
of degree $3$. We show that such a far vertex is always certified by a $4$-critical triangle-free
subgraph of the graph obtained by joining the two vertices. As a consequence, every minimal prime
graph complement on at most $11$ vertices has diameter $2$, while far vertices first appear on $12$
vertices; one of the four $12$-vertex examples is the Chv\'atal graph minus an edge, which is the graph
$N_{12}$ of Hovey et al. We prove a ``seed lemma'' which reduces the construction of examples to a
local check, give constructions from $4$-critical graphs, and exhibit an explicit infinite family
$\Gamma_m$ of twin-free examples, each of which is one non-edge away from being maximal
triangle-free. We complement the theory with an exhaustive computer enumeration up to $14$ vertices.
\end{abstract}

\section{Introduction}

The \emph{prime graph} (or \emph{Gruenberg--Kegel graph}) of a finite group $G$ has as vertices the
primes dividing $|G|$, two primes $p\neq q$ being adjacent if and only if $G$ contains an element of
order $pq$. By the main theorem of Gruber, Keller, Lewis, Naughton and Strasser \cite{GKLNS}, a simple
graph is isomorphic to the prime graph of a finite solvable group if and only if its complement is
triangle-free and $3$-colorable. This purely graph-theoretic description has led to a number of
subsequent investigations \cite{FHHKS, FHHKSY, HKKPR, HKKLSW}. Prime graphs of solvable groups with as
many Frobenius actions as possible correspond to the following extremal graphs, introduced in
\cite{GKLNS}.

\begin{definition}\label{def:mpg}
A \emph{minimal prime graph} (MPG) is a graph $\Gamma$ on at least two vertices such that
\begin{enumerate}[label=(\arabic*)]
  \item $\overline{\Gamma}$ is triangle-free;
  \item $\overline{\Gamma}$ is $3$-colorable;
  \item $\Gamma$ is connected;
  \item removing any edge from $\Gamma$ yields a graph whose complement violates (1) or (2).
\end{enumerate}
The complement $G=\overline{\Gamma}$ of a minimal prime graph is called a \emph{minimal prime graph
complement} (MPGC). Thus an MPGC is a triangle-free, $3$-colorable graph to which no edge can be
added without creating a triangle or destroying $3$-colorability, and whose complement is connected.
\end{definition}

Throughout the paper we work with complements. Known structural facts include: every MPGC contains an
induced $5$-cycle \cite{GKLNS, HKKLSW}, every vertex lies on a $5$-cycle, every vertex has degree at
least $2$, and every MPGC has diameter $2$ or $3$ \cite{HKKLSW}. Duplicating a vertex of an MPGC
produces another MPGC \cite[Proposition~3.1]{GKLNS}, and graphs obtained from $C_5$ by repeated
duplication, called \emph{reseminant}, were studied in \cite{GKLNS, FHHKS, HKKPR}. The case of minimum degree $2$ has recently been settled completely.

\begin{theorem}[\cite{ADKLZ}]\label{thm:deg2}
If an MPGC $G$ has a vertex of degree $2$, then there is an induced $5$-cycle $S$ in $G$ and three
vertices of $S$, exactly two of which are adjacent, such that $G$ is obtained from $S$ by duplicating
each of these three vertices a suitable number of times. In particular $G$ is reseminant.
\end{theorem}

This answers Question~7 of \cite{HKKLSW}. In the present paper we study the next case: MPGCs in which
some vertex has degree $3$ but none has degree $2$. Our first observation is that the rigidity of
Theorem~\ref{thm:deg2} disappears completely.

\begin{mainthm}[Sections~\ref{sec:reduction} and \ref{sec:gamma}]\label{mainA}
Let $G$ be an MPGC of minimum degree $3$. Then either $G$ is a blow-up of $C_5$, or $G$ is a blow-up
of a twin-free MPGC $H$ of minimum degree $3$ in which the neighbors of some vertex of degree $3$ are
not duplicated. There are infinitely many twin-free MPGCs of minimum degree $3$; examples are the
Petersen graph, the Wagner graph, and the families $H_m$ and $\Gamma_m$ ($m\ge 2$) constructed below.
\end{mainthm}

The new feature of minimum degree $3$ is the possible existence of vertices at distance $3$ from a
vertex of degree $3$. Recall that $G$ is \emph{maximal triangle-free} if every non-edge closes a
triangle, i.e.\ if $G$ has diameter at most $2$. In an MPGC a non-edge may instead be blocked by
$3$-colorability, and this is exactly what produces far vertices.

\begin{mainthm}[Section~\ref{sec:far}]\label{mainB}
Let $X$ be a vertex of degree $3$ in an MPGC $G$, and let $z$ be a vertex with no common neighbor
with $X$ and not adjacent to $X$. Then $d(X,z)=3$, $z$ receives the color of $X$ in every $3$-coloring
of $G$, the three neighbors of $X$ are never monochromatic, and $G+Xz$ contains a $4$-critical
triangle-free subgraph $K$ with $Xz\in E(K)$ and $\deg_K(X)\in\{3,4\}$. Moreover every MPGC on at most
$11$ vertices has diameter $2$, so $|V(G)|\ge 12$, and this bound is attained.
\end{mainthm}

The bound is attained by four graphs on $12$ vertices; one of them is the Chv\'atal graph minus an
edge, which we identify with the graph $N_{12}$ used in \cite[Example~3.2]{HKKLSW} to show that the
diameter of an MPGC can be $3$. Theorem~\ref{mainB} relates far vertices to the Gr\"otzsch graph and
other $4$-critical triangle-free graphs; it is worth noting that the Gr\"otzsch graph also appears in
the study of prime graphs of non-solvable groups in connection with a conjecture of Maslova
\cite[Remark after Theorem~6.6]{FHHKSY}.

Conversely, we show how to construct MPGCs with far vertices. A \emph{seed} is a small graph
satisfying three local conditions (Definition~\ref{def:seed}); the following summarizes
Section~\ref{sec:seeds}.

\begin{mainthm}[Section~\ref{sec:seeds}]\label{mainC}
Every edge-maximal triangle-free $3$-colorable supergraph (on the same vertex set) of a seed is an
MPGC with a vertex of degree $3$ and a vertex at distance $3$ from it, and every such MPGC is itself a
seed. Seeds can be produced from $4$-critical triangle-free graphs $K$ with an edge $xz$ and
$\deg_K(x)\in\{3,4\}$ under an explicit, checkable condition; Mycielskians provide an infinite supply of
such certificates.
\end{mainthm}

Finally, we give an explicit infinite family with a short, largely hand-checkable proof.

\begin{mainthm}[Section~\ref{sec:gamma}]\label{mainD}
For every $m\ge 2$ the graph $\Gamma_m$ of Definition~\ref{def:gamma} is a twin-free MPGC on
$12+3m$ vertices with exactly one vertex $u_0$ of degree $3$. The vertex $w_1$ is at distance $3$ from
$u_0$, and $\{u_0,w_1\}$ is the \emph{only} non-adjacent pair of $\Gamma_m$ without a common neighbor.
\end{mainthm}

Section~\ref{sec:prelim} collects preliminaries, including a discussion of the role of the
connectedness condition (3) (Remark~\ref{rem:connected}). Section~\ref{sec:computations} reports an
exhaustive enumeration up to $14$ vertices, carried out with two independent implementations, and
Section~\ref{sec:open} lists open problems.

\section{Preliminaries}\label{sec:prelim}

All graphs are finite and simple. For a graph $G$ we write $N(v)=N_G(v)$ for the neighborhood of $v$,
$N[v]=N(v)\cup\{v\}$, $\deg(v)=|N(v)|$, $\delta(G)$ for the minimum degree and $d(u,v)$ for the
distance. For a non-edge $uv$ we write $G+uv$ for the graph obtained by adding it. A \emph{coloring}
always means a proper $3$-coloring. A graph $G$ is \emph{$k$-critical} if $\chi(G)=k$ and
$\chi(G-e)<k$ for every edge $e$; a $4$-critical graph has minimum degree at least $3$.

\begin{lemma}[Blocking lemma; cf.\ {\cite[Lemma~3.4]{HKKLSW}}]\label{lem:block}
Let $G$ be an MPGC and let $u,v$ be distinct non-adjacent vertices. Then either $u$ and $v$ have a
common neighbor, or $c(u)=c(v)$ for every coloring $c$ of $G$; in the latter case $G+uv$ is
triangle-free and not $3$-colorable.
\end{lemma}

\begin{proof}
If $u,v$ have no common neighbor, then $G+uv$ is triangle-free, so by maximality it is not
$3$-colorable; that is, no coloring of $G$ gives $u$ and $v$ different colors.
\end{proof}

We say that $u$ and $v$ are \emph{forced} (to the same color) if $c(u)=c(v)$ in every coloring.
Note that the maximality condition (4) only refers to conditions (1) and (2); connectedness plays no
role in it. Its role is described by the following lemma. It is essentially
\cite[Theorem~8.7]{FHHKS}, which states that a graph is a minimal prime graph if and only if its
complement is triangle-free, $3$-colorable, edge-maximal and of chromatic number $3$ (see also
\cite[Lemmas~8.1 and 8.6]{FHHKS} and \cite[Lemma~4.10]{HKKLSW}); we include the short proof.

\begin{lemma}\label{lem:connected}
Let $G$ be a triangle-free $3$-colorable graph on at least two vertices which is edge-maximal with
respect to these two properties. The following are equivalent:
\begin{enumerate}[label=(\roman*)]
\item $\overline{G}$ is disconnected;
\item $G$ is a complete bipartite graph $K_{s,t}$ with $s,t\ge1$;
\item $G$ is bipartite.
\end{enumerate}
In particular, such a graph is an MPGC if and only if it is not bipartite.
\end{lemma}

\begin{proof}
(i)$\Rightarrow$(ii) is \cite[Lemma~4.10]{HKKLSW}: if $\overline G$ is disconnected, then $G$ is the
join of two nonempty vertex sets, and triangle-freeness forces both to be independent.
(ii)$\Rightarrow$(iii) is trivial. For (iii)$\Rightarrow$(i), fix a bipartition $V=P\cup Q$. Adding an
edge between $P$ and $Q$ keeps the graph bipartite, hence triangle-free and $3$-colorable; by
maximality all such edges are present. If $P$ or $Q$ were empty, any edge could be added, which is
impossible since $|V|\ge2$. Hence $G=K_{s,t}$ with $s,t\ge1$, and
$\overline G=K_s\sqcup K_t$ is disconnected.
\end{proof}

\begin{remark}[The role of connectedness]\label{rem:connected}
Lemma~\ref{lem:connected} shows that the connectedness condition (3) only excludes the complete
bipartite graphs $K_{s,t}$; their complements are exactly the disconnected ``possibly disconnected
minimal prime graphs'' of \cite[Lemma~8.1]{FHHKS}, and there are $\lfloor n/2\rfloor$ of them on $n$
vertices. For our purposes this has the following consequences.
\begin{enumerate}[label=(\alph*)]
\item In Theorem~\ref{thm:deg2}, dropping condition (3) would add exactly the graphs $K_{2,t}$; this is
the bipartite case that is excluded in the proof in \cite{ADKLZ}.
\item For minimum degree $3$, dropping (3) adds exactly the graphs $K_{3,t}$ ($t\ge 3$). These have
diameter $2$ and hence no far vertices, so none of the results of Sections~\ref{sec:far}--\ref{sec:gamma}
is affected.
\item In all our constructions condition (3) holds automatically, because the graphs constructed
contain odd cycles.
\end{enumerate}
The distinction that does matter is a different one: an MPGC is maximal triangle-free (every non-edge
is blocked by a triangle) unless some non-edge is blocked only by $3$-colorability. Maximal
triangle-free MPGCs never have far vertices, and all phenomena of Sections~\ref{sec:far}--\ref{sec:gamma}
take place in the gap between the two classes. This gap opens late but grows quickly: among MPGCs
of minimum degree at least $3$, the numbers that are not maximal triangle-free are $0$ for $n\le 11$
vertices, and $4$ of $124$, $38$ of $378$ and $362$ of $1453$ for $n=12,13,14$
(Section~\ref{sec:computations}).
\end{remark}

Two vertices $u\ne v$ are \emph{twins} if $N(u)=N(v)$ (twins in a triangle-free graph are
non-adjacent). Being twins is an equivalence relation; the classes are independent sets, and between
two classes either all or no edges are present. Hence $G$ is a \emph{blow-up} of the induced subgraph
$H$ on a set of class representatives, obtained by replacing each vertex $h$ of $H$ by an independent
set (its class) of size $n_h\ge 1$; equivalently, $G$ arises from $H$ by repeated vertex duplication.
We call $H$ (well defined up to isomorphism) the \emph{core} of $G$. A graph is \emph{twin-free} if it
equals its core. Twins in $G$ are exactly the \emph{true twins} (adjacent vertices with the same
closed neighborhood) of the prime graph $\overline G$. Hence the core of $G$ is the complement of what
\cite[Section~7]{FHHKS} calls the \emph{base} of $\overline G$ (well defined by
\cite[Proposition~7.2]{FHHKS}), and $G$ is twin-free if and only if $\overline G$ is a \emph{base
graph} in the sense of \cite[Section~7]{FHHKS} and \cite[Definition~2.1]{HKKPR}. (In
\cite{HKKLSW} the term ``base graph'' is used in the stronger sense of not arising by vertex
duplication or by the clique generation of \cite[Theorem~5.5]{HKKPR}.)

\begin{lemma}[{\cite[Lemma~4.6]{HKKLSW}}]\label{lem:twin}
If $u,v$ are twins in an MPGC $G$, then $G-v$ is an MPGC. Consequently the core of an MPGC is a
twin-free MPGC, and every MPGC is a blow-up of a twin-free MPGC.
\end{lemma}

Twin-freeness is weaker than the notion of \emph{superminimality} of \cite{HKKLSW} (no vertex can be
deleted so that an MPGC remains; these are the ``super base graphs'' proposed in
\cite[Section~5]{HKKPR}): by Lemma~\ref{lem:twin} every superminimal MPGC is twin-free.

\section{Reduction to twin-free cores, and examples without far vertices}\label{sec:reduction}

\begin{proposition}\label{prop:reduction}
Let $G$ be an MPGC with $\delta(G)=3$ and let $H$ be its core. Then either $H=C_5$, so that $G$ is a
blow-up of $C_5$, or $\delta(H)=3$ and for every vertex $x$ of degree $3$ in $G$, the class $v$ of $x$
has degree $3$ in $H$ and each neighbor of $v$ in $H$ has a class of size $1$.
\end{proposition}

\begin{proof}
Let $x\in V(G)$ lie in the class of $v\in V(H)$. Then
$\deg_G(x)=\sum_{h\in N_H(v)} n_h\ge\deg_H(v)$. If $H$ has a vertex of degree $2$, then by
Theorem~\ref{thm:deg2} $H$ is a blow-up of $C_5$; being twin-free, $H=C_5$. Otherwise
$\delta(H)\ge 3$ by \cite[Corollary~3.9]{HKKLSW}, and $3=\deg_G(x)\ge\deg_H(v)\ge 3$ forces
$\deg_H(v)=3$ and $n_h=1$ for all $h\in N_H(v)$.
\end{proof}

Conversely, duplicating vertices never decreases degrees, so every blow-up of a twin-free MPGC $H$
with $\delta(H)=3$ in which the neighbors of some degree-$3$ vertex are not duplicated has minimum
degree $3$. A blow-up of $C_5$ with class sizes $n_0,\dots,n_4$ (indices modulo $5$) has minimum degree
$\min_i(n_{i-1}+n_{i+1})$. Thus the study of MPGCs of minimum degree $3$ reduces to that of twin-free
MPGCs of minimum degree $3$. There are many of them.

\begin{proposition}\label{prop:petersen}
The Petersen graph and the Wagner graph (the M\"obius ladder on $8$ vertices) are twin-free
$3$-regular MPGCs.
\end{proposition}

\begin{proof}
Both graphs are triangle-free, have diameter $2$ and chromatic number $3$. Diameter $2$ means every
non-edge closes a triangle, so both are edge-maximal; they are non-bipartite, hence MPGCs by
Lemma~\ref{lem:connected}. Twin-freeness is immediate.
\end{proof}

The complement of the Wagner graph is the non-reseminant minimal prime graph on $8$ vertices shown in
\cite[Figure~6]{FHHKS}: by the enumeration in Section~\ref{sec:computations} (or the list in
\cite{Plo22}), the Wagner graph is the only twin-free MPGC on $8$ vertices other than blow-ups of $C_5$.

\begin{definition}\label{def:Hm}
For $m\ge 2$ let $H_m$ be the graph with vertices $X,A,B,C$ and $p_i^a$ for $i\in\{1,2,3\}$ and
$a\in\mathbb{Z}_m$, and with edges
$XA,XB,XC$; $A p_1^a$, $Bp_2^a$, $Cp_3^a$ for all $a$; $p_1^ap_2^a$ and $p_2^ap_3^a$ for all $a$; and
$p_1^ap_3^b$ for all $a\ne b$. Write $P_i=\{p_i^a: a\in\mathbb Z_m\}$.
\end{definition}

\begin{theorem}\label{thm:Hm}
For every $m\ge 2$, $H_m$ is a twin-free, maximal triangle-free MPGC on $3m+4$ vertices with
$\deg(X)=3$. For $m=2$ it is the Petersen graph. For $m\ge 3$ the neighbors $A,B,C$ of $X$ receive
exactly two colors in every coloring.
\end{theorem}

\begin{proof}
\emph{Triangle-free.} A triangle inside $P_1\cup P_2\cup P_3$ would have to be of the form
$p_1^ap_2^bp_3^c$ with $a=b=c$ and $a\ne c$. The neighborhoods $N(X)=\{A,B,C\}$, $N(A)=\{X\}\cup P_1$,
$N(B)=\{X\}\cup P_2$, $N(C)=\{X\}\cup P_3$ are independent.

\emph{Common neighbors.} Two vertices of the same $P_i$ share $A$, $B$ or $C$; $p_1^a,p_2^b$ ($a\ne b$)
share $p_3^b$; $p_2^a,p_3^b$ ($a\neq b$) share $p_1^a$; $p_1^a,p_3^a$ share $p_2^a$. The vertex $X$
shares $A,B,C$ with $P_1,P_2,P_3$, and $A,B,C$ pairwise share $X$. Finally $A$ and $p_2^b$ share $p_1^b$;
$A$ and $p_3^c$ share $p_1^a$ for any $a\ne c$ (here $m\ge2$ is used); $B$ and $p_1^a$, $B$ and $p_3^a$
share $p_2^a$; $C$ and $p_2^b$ share $p_3^b$; $C$ and $p_1^a$ share $p_3^b$ for $b\ne a$. Hence $H_m$ has
diameter $2$, so it is edge-maximal.

\emph{Colorable and non-bipartite.} Color $P_i$ with color $i$, $A,B$ with $3$, $C$ with $1$ and $X$
with $2$. The cycle $XAp_1^0p_2^0B$ has length $5$. By Lemma~\ref{lem:connected}, $H_m$ is an MPGC.

\emph{Twin-free.} The neighborhoods of $X,A,B,C$ are distinct from each other and from those of the
$p_i^a$. Within $P_1$, the vertex $p_1^a$ is the only one adjacent to $p_2^a$; similarly within $P_2$
(via $p_1^a$) and $P_3$ (via $p_2^a$). Vertices in different $P_i$ have different neighbors among
$A,B,C$.

For $m=2$ the graph is cubic with diameter $2$ on $10$ vertices, hence the Petersen graph (the unique
Moore graph of degree $3$). For $m\ge 3$, $p_1^0p_2^0p_3^0p_1^1p_3^2$ is a $5$-cycle in
$P_1\cup P_2\cup P_3$. If $A,B,C$ had a common color $g$, all of $P_1\cup P_2\cup P_3$ would be colored
with the two remaining colors, which is impossible.
\end{proof}

\begin{remark}
A computer check (Section~\ref{sec:computations}) shows that the Petersen graph, the Wagner graph and
$H_3,H_4$ are even superminimal in the sense of \cite{HKKLSW}.
\end{remark}

\section{Far vertices}\label{sec:far}

Throughout this section $G$ is an MPGC, $X$ is a vertex of degree $3$ and $N(X)=\{A,B,C\}$. Following
the notation of the draft that started this project, we let
\[
\Sf=\Sf(X)=\{z\in V(G)\setminus N[X] : N(z)\cap N(X)=\emptyset\}
\]
be the set of vertices at distance at least $3$ from $X$; we call them \emph{far} vertices. Every vertex
outside $N[X]\cup\Sf$ has a neighbor in $N(X)$.

\begin{proposition}\label{prop:far}
Let $z\in\Sf$. Then:
\begin{enumerate}[label=(\alph*)]
\item $c(z)=c(X)$ for every coloring $c$ of $G$;
\item $\Sf$ is an independent set;
\item $z$ has a common neighbor with each of $A$, $B$ and $C$; in particular $d(X,z)=3$;
\item no coloring of $G$ gives $A,B,C$ the same color.
\end{enumerate}
\end{proposition}

\begin{proof}
(a) is Lemma~\ref{lem:block}. (b) Two adjacent vertices of $\Sf$ get different colors, so one of them
differs from $c(X)$, contradicting (a). (c) By (a), $c(z)=c(X)\ne c(A)$ in every coloring, so $z$ and
$A$ are not forced; they are non-adjacent since $z\in \Sf$, so by Lemma~\ref{lem:block} they have a
common neighbor, and similarly for $B$ and $C$. (d) Suppose $c(X)=1$ and $c(A)=c(B)=c(C)=2$. Every
neighbor $w$ of $z$ is different from $X,A,B,C$ and not in $\Sf$ by (b), so $w$ is adjacent to one of
$A,B,C$, whence $c(w)\ne 2$; since $c(z)=1$ by (a), $c(w)=3$. Recoloring $z$ with color $2$ gives a
coloring with $c(z)\ne c(X)$, contradicting (a).
\end{proof}

\begin{proposition}[Certificates]\label{prop:cert}
Let $z\notin N[X]$ with $N(z)\cap N(X)=\emptyset$. Then $z\in\Sf$ and $G+Xz$ is triangle-free and not
$3$-colorable. Consequently $G+Xz$ contains a $4$-critical triangle-free subgraph $K$; every such $K$
contains the edge $Xz$ and satisfies $3\le\deg_K(X)\le4$ and $\deg_K(z)\ge 3$.
\end{proposition}

\begin{proof}
The first statement is Lemma~\ref{lem:block}. A minimal subgraph of $G+Xz$ that is not $3$-colorable
is $4$-critical, hence has minimum degree at least $3$. It must contain $Xz$ since $G$ is
$3$-colorable, and $\deg_K(X)\le\deg_{G+Xz}(X)=4$.
\end{proof}

The smallest triangle-free graph of chromatic number $4$ is the Gr\"otzsch graph on $11$ vertices,
and it is the unique such graph on $11$ vertices \cite{Chv74}. We use the labelling in which the
Gr\"otzsch graph $\G$ consists of a $5$-cycle $u_0u_1u_2u_3u_4$, vertices $w_0,\dots,w_4$ with
$w_i$ adjacent to $u_{i-1}$ and $u_{i+1}$ (indices modulo $5$), and a center $c$ adjacent to all $w_i$;
this is the Mycielskian of $C_5$ \cite{Myc55}. The graph $\G$ has diameter $2$, hence is maximal
triangle-free. The rotation $u_i\mapsto u_{i+1},w_i\mapsto w_{i+1}$ and the reflection
$u_i\mapsto u_{-i},w_i\mapsto w_{-i}$ are automorphisms; under them the edges fall into three orbits,
represented by $u_0u_1$, $u_0w_1$ and $w_0c$.

\begin{theorem}\label{thm:eleven}
Every MPGC on at most $11$ vertices has diameter $2$. Consequently, if an MPGC has a vertex of
degree $3$ with a far vertex, then it has at least $12$ vertices. This bound is attained.
\end{theorem}

\begin{proof}
Let $u,v$ be non-adjacent vertices of an MPGC $G$ without a common neighbor. By
Lemma~\ref{lem:block}, $G+uv$ is triangle-free and not $3$-colorable, so $|V(G)|\ge 11$ by
\cite{Chv74}. If $|V(G)|=11$, then $G+uv$ contains a spanning subgraph isomorphic to $\G$; since $\G$
is maximal triangle-free and $G+uv$ is triangle-free, $G+uv\cong\G$ and $G\cong \G-e$ for an edge
$e$. By symmetry $e$ is one of $u_0u_1$, $u_0w_1$, $w_0c$. Table~\ref{tab:grotzsch} lists, for each of
these, a non-edge of $\G-e$ without a common neighbor (checked directly from the adjacencies above)
together with a $3$-coloring of $\G-e$ plus that non-edge. Hence $\G-e$ is not edge-maximal, a
contradiction. The bound is attained by Example~\ref{ex:G12}.
\end{proof}

\begin{table}[ht]
\centering
\begin{tabular}{lll}
\toprule
removed edge $e$ & addable non-edge & $3$-coloring of $\G-e$ plus the added edge\\
\midrule
$u_0u_1$ & $u_0w_2$ & $\{u_0,u_1,u_3,c\}$, $\{u_2,u_4,w_2,w_4\}$, $\{w_0,w_1,w_3\}$\\
$u_0w_1$ & $u_4w_1$ & $\{u_1,u_4,c\}$, $\{u_2,w_0,w_2,w_4\}$, $\{u_0,u_3,w_1,w_3\}$\\
$w_0c$   & $w_0w_1$ & $\{u_0,u_2,w_0,c\}$, $\{u_1,u_3,w_1,w_3\}$, $\{u_4,w_2,w_4\}$\\
\bottomrule
\end{tabular}
\caption{The Gr\"otzsch graph minus an edge is never an MPGC.}\label{tab:grotzsch}
\end{table}

\begin{example}\label{ex:G12}
Let $G_{12}$ be obtained from $\G$ by deleting the edge $u_0w_1$ and adding a new vertex $t$ adjacent
to $u_1,u_4,w_1$ (Figure~\ref{fig:G12}). Its neighborhoods are listed in Table~\ref{tab:G12}.

\begin{figure}[ht]
\centering
\begin{tikzpicture}[scale=1.05,every node/.style={circle,draw,inner sep=1.5pt,minimum size=17pt,font=\small}]
\foreach \i in {0,...,4}{
  \node (u\i) at ({90+72*\i}:2.7) {$u_{\i}$};
  \node (w\i) at ({90+72*\i}:1.45) {$w_{\i}$};}
\node (c) at (0,0) {$c$};
\node (t) at (0,4.2) {$t$};
\foreach \i/\j in {0/1,1/2,2/3,3/4,4/0} \draw (u\i)--(u\j);
\foreach \i/\a/\b in {0/4/1,1/0/2,2/1/3,3/2/4,4/3/0}{
  \ifnum\i=1 \draw (w\i)--(u\b); \else \draw (w\i)--(u\a); \draw (w\i)--(u\b); \fi
  \draw (w\i)--(c);}
\draw[dashed,red] (w1)--(u0);
\draw (t)--(u1); \draw (t)--(u4); \draw (t)--(w1);
\end{tikzpicture}
\caption{The graph $G_{12}$. The dashed pair $u_0w_1$ is a non-edge; adding it creates the Gr\"otzsch
graph.}\label{fig:G12}
\end{figure}
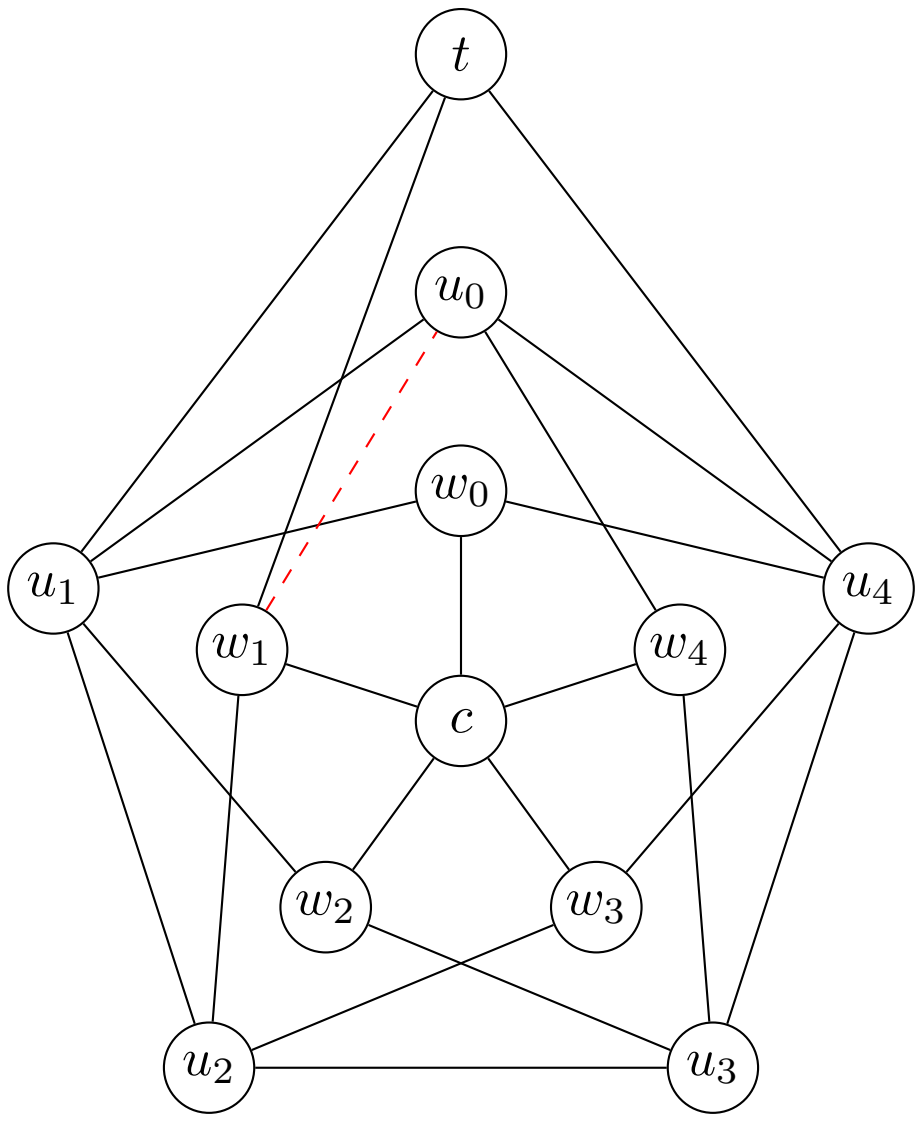

\begin{table}[ht]
\centering\small
\begin{tabular}{ll@{\qquad}ll}
\toprule
$v$ & $N(v)$ & $v$ & $N(v)$\\
\midrule
$u_0$ & $u_1,u_4,w_4$ & $w_0$ & $u_1,u_4,c$\\
$u_1$ & $u_0,u_2,w_0,w_2,t$ & $w_1$ & $u_2,c,t$\\
$u_2$ & $u_1,u_3,w_1,w_3$ & $w_2$ & $u_1,u_3,c$\\
$u_3$ & $u_2,u_4,w_2,w_4$ & $w_3$ & $u_2,u_4,c$\\
$u_4$ & $u_0,u_3,w_0,w_3,t$ & $w_4$ & $u_0,u_3,c$\\
$c$ & $w_0,w_1,w_2,w_3,w_4$ & $t$ & $u_1,u_4,w_1$\\
\bottomrule
\end{tabular}

\medskip
\begin{tabular}{l>{\raggedright\arraybackslash}p{12.5cm}}
\toprule
$a$ & non-neighbors $b$ of $a$ (later in the order $u_0,\dots,u_4,w_0,\dots,w_4,c,t$) with a common neighbor, written $b{:}\,$witness\\
\midrule
$u_0$ & $u_2{:}u_1$, $u_3{:}u_4$, $w_0{:}u_1$, $w_1{:}\,$--, $w_2{:}u_1$, $w_3{:}u_4$, $c{:}w_4$, $t{:}u_1$\\
$u_1$ & $u_3{:}u_2$, $u_4{:}u_0$, $w_1{:}u_2$, $w_3{:}u_2$, $w_4{:}u_0$, $c{:}w_0$\\
$u_2$ & $u_4{:}u_3$, $w_0{:}u_1$, $w_2{:}u_1$, $w_4{:}u_3$, $c{:}w_1$, $t{:}u_1$\\
$u_3$ & $w_0{:}u_4$, $w_1{:}u_2$, $w_3{:}u_2$, $c{:}w_2$, $t{:}u_4$\\
$u_4$ & $w_1{:}t$, $w_2{:}u_3$, $w_4{:}u_0$, $c{:}w_0$\\
$w_0$ & $w_1{:}c$, $w_2{:}u_1$, $w_3{:}u_4$, $w_4{:}c$, $t{:}u_1$\\
$w_1$ & $w_2{:}c$, $w_3{:}u_2$, $w_4{:}c$\\
$w_2$ & $w_3{:}c$, $w_4{:}u_3$, $t{:}u_1$\\
$w_3$ & $w_4{:}c$, $t{:}u_4$\\
$w_4$ & $t{:}\,$--\\
$c$ & $t{:}w_1$\\
\bottomrule
\end{tabular}
\caption{Neighborhoods of $G_{12}$, and a common neighbor for every non-edge. The only non-edges
without a common neighbor are $u_0w_1$ and $w_4t$.}\label{tab:G12}
\end{table}

\begin{proposition}\label{prop:G12}
$G_{12}$ is a twin-free MPGC with minimum degree $3$, in which $\deg(u_0)=3$ and
$\Sf(u_0)=\{w_1\}$.
\end{proposition}

\begin{proof}
\emph{Triangle-free:} $\G$ is triangle-free and $N(t)=\{u_1,u_4,w_1\}$ is independent.
\emph{Colorable:} $\{u_1,u_4,c\}$, $\{u_2,w_0,w_2,w_4,t\}$, $\{u_0,u_3,w_1,w_3\}$ is a coloring.
\emph{Maximal:} by Table~\ref{tab:G12} every non-edge other than $u_0w_1$ and $w_4t$ has a common
neighbor. The graph $G_{12}+u_0w_1$ contains $\G$, so it is not $3$-colorable. The permutation
$u_0\leftrightarrow t$, $w_1\leftrightarrow w_4$, $u_1\leftrightarrow u_4$, $u_2\leftrightarrow u_3$,
$w_2\leftrightarrow w_3$ (fixing $w_0$ and $c$) is an automorphism of $G_{12}$, as one checks on
Table~\ref{tab:G12}, and it maps $u_0w_1$ to $tw_4$; hence $G_{12}+tw_4$ is not $3$-colorable either.
\emph{Non-bipartite:} it contains the $5$-cycle $u_0u_1u_2u_3u_4$. So $G_{12}$ is an MPGC by
Lemma~\ref{lem:connected}. The neighborhoods in Table~\ref{tab:G12} are pairwise distinct and of
size at least $3$. Finally $N(u_0)\cap N(w_1)=\emptyset$ and $u_0w_1\notin E$.
\end{proof}
\end{example}

\begin{remark}[The graph $N_{12}$ of \cite{HKKLSW}]\label{rem:N12}
By our enumeration (Section~\ref{sec:computations}), exactly four MPGCs on $12$ vertices are not maximal
triangle-free, and in each of them some vertex of degree $3$ has a far vertex. One of the four is
$G_{12}$. Another is the Chv\'atal graph
\cite{Chv70} (the smallest $4$-regular triangle-free $4$-chromatic graph) with one edge removed; this
works for $4$ of its $24$ edges. In \cite[Example~3.2]{HKKLSW} an MPGC $N_{12}$ of diameter $3$ on
$12$ vertices was used to show that the proof of \cite[Lemma~4.1]{GKLNS} needed correction. Since
$N_{12}$ has diameter $3$, it is not a blow-up of $C_5$ and hence has minimum degree at least $3$, so it
is one of our four graphs. Exactly one of them has a coloring with three classes of size $4$ in which
the non-adjacent pairs between two of the classes form the tree shown in \cite[Figure~2]{HKKLSW};
this graph is the Chv\'atal graph minus an edge. Hence $N_{12}$ is the Chv\'atal graph minus an edge,
and its distance-$3$ pair $B1,B4$ consists of two vertices of degree $3$, each far from the other.

The existence of graphs that are triangle-free, $3$-colorable and edge-maximal but not maximal
triangle-free was already pointed out in \cite[Remark after Theorem~8.7]{FHHKS}, with reference to an
example on $12$ vertices posted on MathOverflow \cite{MO}; we were not able to access that post to
compare. Theorem~\ref{thm:eleven} is consistent with the counts reported in \cite{AskSage}: for
$3\le n\le 10$ the triangle-free, $3$-colorable, edge-maximal graphs on $n$ vertices are exactly the
maximal triangle-free graphs, while for $n=11$ there is one fewer, the difference being the
Gr\"otzsch graph, which is maximal triangle-free but not $3$-colorable. (These counts include the
complete bipartite graphs $K_{s,t}$; subtracting the $\lfloor n/2\rfloor$ of them gives the numbers
$6,12,26,55$ of MPGCs on $8,9,10,11$ vertices.)
\end{remark}

\section{Seeds and constructions}\label{sec:seeds}

\begin{definition}\label{def:seed}
Let $G_0$ be a triangle-free $3$-colorable graph with vertices $x,z$ such that $\deg(x)=3$,
$z\notin N[x]$ and $N(x)\cap N(z)=\emptyset$. Then $G_0$ is a \emph{seed for $(x,z)$} if
\begin{enumerate}[label=(S\arabic*)]
\item $G_0+xz$ is not $3$-colorable;
\item every vertex $w\notin N[x]\cup\{z\}$ has a neighbor in $N(x)$, or $G_0+xw$ is not $3$-colorable;
\item every $y\in N(x)$ has a common neighbor with $z$.
\end{enumerate}
A \emph{saturation} of a graph $G_0$ is a graph obtained from $G_0$ by adding edges (but no vertices)
which is triangle-free, $3$-colorable, and edge-maximal with these properties.
\end{definition}

Saturations exist, since one may add admissible edges one at a time.

\begin{lemma}[Seed lemma]\label{lem:seed}
Let $G_0$ be a seed for $(x,z)$ and let $G$ be a saturation of $G_0$. Then $G$ is an MPGC with
$N_G(x)=N_{G_0}(x)$, $\delta(G)=3$ and $z\in \Sf(x)$. Conversely, if $G$ is an MPGC with a vertex $x$
of degree $3$ and $z\in\Sf(x)$, then $G$ is a seed for $(x,z)$.
\end{lemma}

\begin{proof}
We first note that blocked non-edges stay blocked: if $u,v$ have a common neighbor, they keep it when
edges are added; and if $G_0+uv$ is not $3$-colorable, then neither is $G'+uv$ for any supergraph $G'$
of $G_0$ on the same vertex set. By (S1) and (S2), every non-edge at $x$ is blocked in $G_0$, so no edge
at $x$ is ever added and $N_G(x)=N_{G_0}(x)$. By (S3) and $N(x)\cap N(z)=\emptyset$, every pair $y,z$
with $y\in N(x)$ is a non-edge blocked by a triangle, so no such edge is added and
$N_G(x)\cap N_G(z)=\emptyset$; thus $z\in\Sf(x)$. The graph $G$ is triangle-free, $3$-colorable and
edge-maximal by construction. By (S1), $G_0$ is not bipartite, so neither is $G$, and $G$ is an MPGC by
Lemma~\ref{lem:connected}. If $G$ had a vertex of degree $2$, it would be a blow-up of $C_5$ by
Theorem~\ref{thm:deg2} and have diameter $2$, contradicting $d(x,z)=3$; hence $\delta(G)=3$.

Conversely let $G$ be an MPGC with $\deg(x)=3$ and $z\in\Sf(x)$. Then (S1) holds by
Proposition~\ref{prop:cert}. If $w\notin N[x]\cup\{z\}$ has no neighbor in $N(x)$, then by
Lemma~\ref{lem:block} it is forced to the color of $x$, so $G+xw$ is not $3$-colorable; this is (S2).
For $y\in N(x)$ we have $y\notin N(z)$ and $c(y)\ne c(x)=c(z)$ in every coloring, so $y$ and $z$ are
not forced and have a common neighbor by Lemma~\ref{lem:block}; this is (S3).
\end{proof}

The seed lemma reduces the construction of examples to producing seeds. By
Proposition~\ref{prop:cert}, every far vertex comes with a $4$-critical certificate $K$ in which $x$ has
degree $3$ or $4$. We now show how to turn certificates into seeds.

\begin{theorem}[Certificates with $\deg_K(x)=4$]\label{thm:A4}
Let $K$ be a triangle-free graph which is not $3$-colorable, let $xz\in E(K)$ with $\deg_K(x)=4$, and
assume that $K-xz$ is $3$-colorable (this holds if $K$ is $4$-critical). Write
$N_x=N_K(x)\setminus\{z\}$ and assume
\begin{enumerate}
\item[(H)] every vertex $w\notin N_K[x]$ has a neighbor in $N_x$, or receives the color of $x$ in every
coloring of $K-xz$.
\end{enumerate}
Let $G_0$ be obtained from $K-xz$ by adding new vertices, each adjacent to at least one vertex of
$N_x$ and not to $x$, and by adding edges not incident with $x$ and not joining $z$ to $N_x$, in such a
way that $G_0$ is triangle-free and $3$-colorable and every $y\in N_x$ has a common neighbor with $z$ in
$G_0$. Then $G_0$ is a seed for $(x,z)$. Such a $G_0$ always exists: one may add, for each
$y\in Y=\{y\in N_x: N_K(y)\cap N_K(z)=\{x\}\}$, a new vertex $v_y$ adjacent to $y$ and $z$.
\end{theorem}

\begin{proof}
In every coloring $\varphi$ of $K-xz$ we have $\varphi(x)=\varphi(z)$, as otherwise $\varphi$ would
color $K$; the same holds for colorings of $G_0$, which restrict to colorings of $K-xz$. Hence (S1)
holds. We have $N_{G_0}(x)=N_x$, so $\deg(x)=3$; $N_x\cap N_K(z)=\emptyset$ as $K$ is triangle-free, and
no edges from $z$ to $N_x$ were added, so $N(x)\cap N(z)=\emptyset$. For (S2), a new vertex has a
neighbor in $N_x$ by construction; an old vertex $w$ either has a neighbor in $N_x$ already in $K$, or
is forced to the color of $x$ in $K-xz$, and then also in $G_0$, so $G_0+xw$ is not $3$-colorable. (S3)
is assumed. For the canonical choice, $v_y$ creates no triangle because $y$ and $z$ are non-adjacent
(both are neighbors of $x$ in $K$), the new vertices are pairwise non-adjacent, and $v_y$ can be given
the third color since $\varphi(y)\ne\varphi(x)=\varphi(z)$.
\end{proof}

\begin{proposition}\label{prop:onevertex}
Under the hypotheses of Theorem~\ref{thm:A4}, $|Y|\le 1$. In particular the canonical seed has at most
$|V(K)|+1$ vertices.
\end{proposition}

\begin{proof}
Write $N_x=\{y_1,y_2,a\}$ and suppose $y_1,y_2\in Y$. Let $w\in N_K(z)\setminus\{x\}$. Then $w$ is not
adjacent to $x$ (no triangles) nor to $y_1,y_2$ (by definition of $Y$). In every coloring of $K-xz$ we
have $\varphi(w)\ne\varphi(z)=\varphi(x)$, so $w$ is not forced to the color of $x$, and (H) gives
$w\in N(a)$. Hence $N_K(z)\subseteq N_K(a)$, and $a\notin N_K(z)$. Take a coloring $\varphi$ of $K-xz$
and recolor $z$ with $\varphi(a)$: every $K$-neighbor of $z$, including $x$, is a neighbor of $a$ and so
has a color different from $\varphi(a)$. This is a coloring of $K$, a contradiction.
\end{proof}

Without (H) the conclusion fails: among all triples $(K,x,z)$ with $K$ $4$-critical triangle-free on
at most $14$ vertices and $\deg_K(x)=4$, there are $1013$ with $|Y|=2$ and $56$ with $|Y|=3$.

\begin{theorem}[Certificates with $\deg_K(x)=3$]\label{thm:A3}
Let $K$ be triangle-free and not $3$-colorable, let $xz\in E(K)$ with $\deg_K(x)=3$ and $K-xz$
$3$-colorable, and let $N_K(x)\setminus\{z\}=\{a_1,a_2\}$. Let $W$ be the set of vertices
$w\notin N_K[x]$ that have no neighbor in $\{a_1,a_2\}$ and are not forced to the color of $x$ in
$K-xz$. Assume that $W$ is independent and that some coloring of $K-xz$ uses at most two colors on
$W\cup\{x\}$. Let $G_1$ be obtained from $K-xz$ by adding a new vertex $a$ adjacent to $x$ and to all
vertices of $W$. Then every graph $G_0$ obtained from $G_1$ as in Theorem~\ref{thm:A4} (with
$N_x=\{a_1,a_2,a\}$) is a seed for $(x,z)$; in particular one may add a vertex $v_y$ adjacent to $y$ and
$z$ for each $y\in\{a_1,a_2,a\}$ without a common neighbor with $z$.
\end{theorem}

\begin{proof}
The neighborhood $\{x\}\cup W$ of $a$ is independent ($W$ is independent and $W\cap N(x)=\emptyset$), so
$G_1$ is triangle-free, and the assumed coloring extends by giving $a$ the color missing on
$W\cup\{x\}$. Now $N_{G_1}(x)=\{a_1,a_2,a\}$, and $a\notin N(z)$. Every vertex $w\notin N_K[x]$ either
has a neighbor in $\{a_1,a_2\}$, or lies in $W$ and is adjacent to $a$, or is forced to the color of $x$.
With these observations the proof of Theorem~\ref{thm:A4} applies verbatim; for the vertex $v_a$ note
that $a$ and $z$ get different colors since $\varphi(a)\ne\varphi(x)=\varphi(z)$.
\end{proof}

Note that a vertex of $W$ adjacent to $z$ can never be forced to the color of $x$; so whenever $W$
meets $N(z)$, the new neighbor $a$ of $x$ automatically has a common neighbor with $z$.

\subsection*{An infinite family of certificates}

Theorems~\ref{thm:A4} and \ref{thm:A3} need certificates satisfying (H). Mycielskians provide an
infinite supply. Recall that the Mycielskian $M(F)$ of a graph $F$ has vertices $u_y,w_y$ ($y\in V(F)$)
and $c$, with $u_yu_{y'}$, $u_yw_{y'}$ for $yy'\in E(F)$ and $w_yc$ for all $y$; if $F$ is triangle-free
then so is $M(F)$, and $\chi(M(F))=\chi(F)+1$ \cite{Myc55}.

\begin{theorem}\label{thm:myc}
Let $P,Q$ be disjoint nonempty sets and $B$ a bipartite graph between $P$ and $Q$ with at least one
edge. Let $F_B$ be obtained from $B$ by adding vertices $v,v_1,v_2$ with $v_1$ adjacent to $v$ and all
of $P$, and $v_2$ adjacent to $v$ and all of $Q$. Let $K_B=M(F_B)$, $x=u_v$ and $z=w_{v_1}$. Then
$(K_B,x,z)$ satisfies the hypotheses of Theorem~\ref{thm:A4}, and $Y=\{u_{v_2}\}$.
\end{theorem}

\begin{proof}
$F_B$ is triangle-free: $P$ and $Q$ are independent, $v_1v_2\notin E$, and $N(v)=\{v_1,v_2\}$. It is
$3$-colorable (color $v_1$ and $Q$ with $1$, $v_2$ and $P$ with $2$, $v$ with $3$) and contains the
$5$-cycle $vv_1pqv_2$ for any edge $pq$ of $B$. Hence $K_B$ is triangle-free with $\chi(K_B)=4$, and
$N(x)=\{u_{v_1},u_{v_2},w_{v_1},w_{v_2}\}$.

A coloring of $K_B-xz$: color $u_y$ by the coloring of $F_B$ just given, $c$ with $1$, $w_y$ with $2$
for $y\in P\cup\{v_2\}$, and $w_y$ with $3$ for $y\in Q\cup\{v,v_1\}$. One checks: for $y\in P$, the
$u$-neighbors of $w_y$ lie in $\{u_{v_1}\}\cup u_Q$ (color $1$); for $y\in Q$ they lie in
$\{u_{v_2}\}\cup u_P$ (color $2$); $w_{v_1}$ now sees only $u_P$ (color $2$) and $c$; $w_{v_2}$ sees
$u_v$ (color $3$), $u_Q$ and $c$ (color $1$); $w_v$ sees $u_{v_1},u_{v_2}$ (colors $1,2$).

(H): for $y\in P$ both $u_y$ and $w_y$ are adjacent to $u_{v_1}$; for $y\in Q$ both are adjacent to
$u_{v_2}$; $w_v$ is adjacent to $u_{v_1}$; and $c$ is adjacent to $w_{v_2}$. Finally
$N(z)\setminus\{x\}=u_P\cup\{c\}$, so $u_{v_1}$ (adjacent to $u_P$) and $w_{v_2}$ (adjacent to $c$) have a
common neighbor with $z$, while $N(u_{v_2})=\{u_v,w_v\}\cup u_Q\cup w_Q$ does not meet $N(z)\setminus\{x\}$.
\end{proof}

For $B$ a single edge, $K_B$ is the Gr\"otzsch graph, the canonical seed is $G_{12}$ minus the edge
$tu_1$, and $G_{12}$ is a saturation of it. For larger $B$ every saturation we computed (with $B$ a
matching or a path and $|P|\le 4$) had a $12$-vertex core, so this family seems to produce new
examples only up to blow-up. Section~\ref{sec:gamma} gives a family that does not collapse.

\begin{remark}[Coverage]\label{rem:coverage}
By the seed lemma, every MPGC with a far vertex is a saturation of a seed; the content of
Theorems~\ref{thm:A4} and \ref{thm:A3} is that seeds can be built from a certificate by local
operations. Computationally (Section~\ref{sec:computations}): every MPGC on $12$ or $13$ vertices
with a degree-$3$ vertex $x$ having a far vertex $z$ arises from Theorem~\ref{thm:A4} (all $4$ graphs on
$12$ vertices and $35$ of the $36$ on $13$ vertices) or from Theorem~\ref{thm:A3} (the remaining graph on
$13$ vertices, whose only certificate is the Gr\"otzsch graph with $\deg_K(x)=3$). In all $985$
saturations of seeds from Theorems~\ref{thm:A4} and \ref{thm:A3} that we computed from $4$-critical
graphs on at most $14$ vertices, the conclusion of the seed lemma was confirmed.
\end{remark}

\section{Amalgamation and the family \texorpdfstring{$\Gamma_m$}{Gamma\_m}}\label{sec:gamma}

\begin{lemma}[Amalgamation]\label{lem:amalg}
Let $S$ be a seed for $(x,z)$ and let $H$ be a triangle-free graph with
$V(S)\cap V(H)=N_S[x]$, such that $H$ and $S$ induce the same graph (a star) on $N_S[x]$ and every
vertex of $H$ outside $N_S[x]$ is adjacent to a vertex of $N_S(x)$. If $S\cup H$ is $3$-colorable, then
$S\cup H$ is a seed for $(x,z)$.
\end{lemma}

\begin{proof}
There are no edges between $V(S)\setminus N_S[x]$ and $V(H)\setminus N_S[x]$, and $N_S[x]$ induces a
star, so every triangle of $S\cup H$ lies in $S$ or in $H$. The vertex $x$ gains no neighbors; (S1)
persists since $S+xz\subseteq (S\cup H)+xz$; vertices of $H$ satisfy (S2) by adjacency to $N(x)$, and
vertices of $S$ as before (forcing passes to supergraphs); (S3) is unchanged.
\end{proof}

Amalgamating the canonical seed of Theorem~\ref{thm:myc} (for $B$ a single edge) with $H_m$ via the identification
$X=u_0$, $A=u_1$, $B=u_4$, $C=w_4$, and saturating in a uniform way leads to the following graphs.

\begin{definition}\label{def:gamma}
For $m\ge2$ let $\Gamma_m$ be the graph obtained from the Gr\"otzsch graph $\G$ as follows: delete the
edge $u_0w_1$; add a vertex $t$ adjacent to $u_4,w_1,w_2,w_4$; add vertices $p_i^a$
($i\in\{1,2,3\}$, $a\in\mathbb Z_m$) with $P_i=\{p_i^a\}$, edges $p_1^ap_2^a$, $p_2^ap_3^a$ for all $a$
and $p_1^ap_3^b$ for $a\ne b$; and join
\[
P_1 \text{ completely to } \{u_1,u_3,w_3,t\},\qquad P_2 \text{ to } \{u_2,u_4,w_2\},\qquad
P_3 \text{ to } \{w_0,w_1,w_4\}.
\]
\end{definition}

\begin{table}[ht]
\centering\small
\begin{tabular}{ll@{\qquad}ll}
\toprule
$v$ & $N(v)$ & $v$ & $N(v)$\\
\midrule
$u_0$ & $u_1,u_4,w_4$ & $w_0$ & $u_1,u_4,c$; $P_3$\\
$u_1$ & $u_0,u_2,w_0,w_2$; $P_1$ & $w_1$ & $u_2,c,t$; $P_3$\\
$u_2$ & $u_1,u_3,w_1,w_3$; $P_2$ & $w_2$ & $u_1,u_3,c,t$; $P_2$\\
$u_3$ & $u_2,u_4,w_2,w_4$; $P_1$ & $w_3$ & $u_2,u_4,c$; $P_1$\\
$u_4$ & $u_0,u_3,w_0,w_3,t$; $P_2$ & $w_4$ & $u_0,u_3,c,t$; $P_3$\\
$c$ & $w_0,w_1,w_2,w_3,w_4$ & $t$ & $u_4,w_1,w_2,w_4$; $P_1$\\
$p_1^a$ & $u_1,u_3,w_3,t$; $p_2^a$; $p_3^b$ ($b\ne a$) & $p_3^a$ & $w_0,w_1,w_4$; $p_2^a$; $p_1^b$ ($b\ne a$)\\
$p_2^a$ & $u_2,u_4,w_2$; $p_1^a,p_3^a$ & & \\
\bottomrule
\end{tabular}

\medskip
\begin{tabular}{l>{\raggedright\arraybackslash}p{12.5cm}}
\toprule
$a$ & non-neighbors $b$ of $a$ among $u_0,\dots,u_4,w_0,\dots,w_4,c,t$ (later in this order), written $b{:}\,$common neighbor\\
\midrule
$u_0$ & $u_2{:}u_1$, $u_3{:}u_4$, $w_0{:}u_1$, $w_1{:}\,$--, $w_2{:}u_1$, $w_3{:}u_4$, $c{:}w_4$, $t{:}u_4$\\
$u_1$ & $u_3{:}u_2$, $u_4{:}u_0$, $w_1{:}u_2$, $w_3{:}u_2$, $w_4{:}u_0$, $c{:}w_0$, $t{:}w_2$\\
$u_2$ & $u_4{:}u_3$, $w_0{:}u_1$, $w_2{:}u_1$, $w_4{:}u_3$, $c{:}w_1$, $t{:}w_1$\\
$u_3$ & $w_0{:}u_4$, $w_1{:}u_2$, $w_3{:}u_2$, $c{:}w_2$, $t{:}u_4$\\
$u_4$ & $w_1{:}t$, $w_2{:}u_3$, $w_4{:}u_0$, $c{:}w_0$\\
$w_0$ & $w_1{:}c$, $w_2{:}u_1$, $w_3{:}u_4$, $w_4{:}c$, $t{:}u_4$\\
$w_1$ & $w_2{:}c$, $w_3{:}u_2$, $w_4{:}c$\\
$w_2$ & $w_3{:}c$, $w_4{:}u_3$\\
$w_3$ & $w_4{:}c$, $t{:}u_4$\\
$c$ & $t{:}w_1$\\
\bottomrule
\end{tabular}
\caption{Neighborhoods in $\Gamma_m$, and common neighbors for the non-edges among the twelve
``Gr\"otzsch-side'' vertices. Only $u_0w_1$ has none.}\label{tab:gamma}
\end{table}

\begin{theorem}\label{thm:gamma}
For every $m\ge 2$, $\Gamma_m$ is a twin-free MPGC on $12+3m$ vertices. The vertex $u_0$ is its unique
vertex of degree $3$, $\Sf(u_0)=\{w_1\}$, and $u_0w_1$ is the only non-adjacent pair of $\Gamma_m$ without
a common neighbor.
\end{theorem}

\begin{proof}
Call $u_0,\dots,u_4,w_0,\dots,w_4,c,t$ the \emph{Gr\"otzsch-side} vertices; the neighborhoods are
listed in Table~\ref{tab:gamma}. We write $\mathcal A_1=\{u_1,u_3,w_3,t\}$, $\mathcal A_2=\{u_2,u_4,w_2\}$,
$\mathcal A_3=\{w_0,w_1,w_4\}$ for the sets joined to $P_1,P_2,P_3$.

\emph{Triangle-free.} On the Gr\"otzsch side we have $\G-u_0w_1$ together with $t$, whose neighbors
$u_4,w_1,w_2,w_4$ are pairwise non-adjacent. The graph induced on $P_1\cup P_2\cup P_3$ is triangle-free
as in Theorem~\ref{thm:Hm}. A triangle with two vertices in different parts and one Gr\"otzsch-side
vertex is impossible since the sets $\mathcal A_i$ are pairwise disjoint; a triangle with one part vertex
in $P_i$ and two Gr\"otzsch-side vertices is impossible since each $\mathcal A_i$ is independent.

\emph{$3$-colorable.} The classes
$\{u_0,u_3,w_0,w_1,w_3\}\cup P_2$, $\{u_1,c,t\}\cup P_3$, $\{u_2,u_4,w_2,w_4\}\cup P_1$
form a coloring, as one checks on Table~\ref{tab:gamma}.

\emph{Common neighbors.} For Gr\"otzsch-side pairs see Table~\ref{tab:gamma}. For two part vertices:
two vertices of $P_1$ (resp.\ $P_2$, $P_3$) share $u_1$ (resp.\ $u_4$, $w_4$); $p_1^a,p_2^b$ ($a\neq b$)
share $p_3^b$; $p_2^a,p_3^b$ ($a\ne b$) share $p_1^a$; and $p_1^a,p_3^a$ share $p_2^a$. For a
Gr\"otzsch-side vertex $g$ and a part vertex $p$ not adjacent to $g$:
if $g\in\mathcal A_1$, then $g$ and $p_2^a$ share $p_1^a$, and $g$ and $p_3^a$ share $p_1^b$ for any $b\ne a$;
if $g\in\mathcal A_2$, then $g$ shares $p_2^a$ with both $p_1^a$ and $p_3^a$;
if $g\in\mathcal A_3$, then $g$ and $p_2^a$ share $p_3^a$, and $g$ and $p_1^a$ share $p_3^b$ for $b\ne a$;
$u_0$ meets $P_1,P_2,P_3$ through $u_1,u_4,w_4$; and $c$ meets them through $w_3,w_2,w_0$.
(Here $m\ge 2$ is used.) Hence $u_0w_1$ is the only non-edge without a common neighbor.

\emph{Maximality.} $\Gamma_m+u_0w_1$ contains $\G$ and is therefore not $3$-colorable; all other
non-edges close triangles. $\Gamma_m$ contains the $5$-cycle $u_0u_1u_2u_3u_4$, so it is an MPGC by
Lemma~\ref{lem:connected}.

\emph{Degrees and twins.} We have $\deg(u_0)=3$ and $\deg(c)=\deg(p_2^a)=5$; all other degrees are
$m+3$ or more (for instance $\deg(w_0)=\deg(w_1)=\deg(w_3)=\deg(p_3^a)=m+3$), hence at least $5$. The
twelve Gr\"otzsch-side neighborhoods in Table~\ref{tab:gamma} are pairwise distinct. A Gr\"otzsch-side
vertex adjacent to a vertex of $P_i$ is adjacent to all of $P_i$, whereas each part vertex has exactly
one neighbor in some other part ($p_1^a$ and $p_3^a$ in $P_2$, and $p_2^a$ in $P_1$); as $m\ge2$, no part
vertex is a twin of a Gr\"otzsch-side vertex. Part vertices in different parts have different
Gr\"otzsch-side neighbors, and within one part $p_i^a$ is distinguished by its neighbor $p_2^a$ (for
$i=1,3$) or $p_1^a$ (for $i=2$).
\end{proof}

\begin{corollary}\label{cor:infinite}
There are infinitely many twin-free MPGCs with minimum degree $3$ in which a vertex of degree $3$ has a
far vertex; for instance on $12$ vertices ($G_{12}$) and on every number $n\ge 18$ of vertices divisible
by $3$ ($\Gamma_{(n-12)/3}$). Each $\Gamma_m$ is maximal triangle-free except for a single non-edge.
\end{corollary}

\begin{remark}
The graphs $\Gamma_m$ are not superminimal in the sense of \cite{HKKLSW} (checked for $m\le 4$), whereas
$G_{12}$ is. Both $G_{12}$ and $\Gamma_m$ ($m\le 4$) satisfy the property asked for in
\cite[Question~5]{HKKLSW}: every edge lies on a $5$-cycle.
\end{remark}

\section{Computations}\label{sec:computations}

We generated all connected triangle-free graphs of minimum degree at least $3$ on $n\le 14$ vertices
with \texttt{geng} from the \texttt{nauty} package \cite{MP14} (options \texttt{-tc -d3}); since every
MPGC is connected and, by Theorem~\ref{thm:deg2}, every MPGC with a vertex of degree $2$ is a blow-up of
$C_5$, this covers all MPGCs of minimum degree $3$. Each graph was tested for $3$-colorability,
edge-maximality and non-bipartiteness. The same generator was used to list the $4$-critical
triangle-free graphs on at most $14$ vertices.

Two independent implementations were used.
\emph{Implementation~1} filters graphs with a C program using bitset adjacency and backtracking
$3$-colorability; analysis of individual graphs used Python and \texttt{networkx}.
\emph{Implementation~2} shares no code with the first: it uses its own \texttt{graph6} decoder,
set-based adjacency, and decides $3$-colorability with the SAT solver PicoSAT \cite{Bie08} via
\texttt{pycosat}. Table~\ref{tab:enum} summarizes the results.

\begin{table}[ht]
\centering\small\setlength{\tabcolsep}{5pt}
\begin{tabular}{rrrrrrrr}
\toprule
 & MPGC & not max. & & twin-free & with far & far, & $4$-critical\\
$n$ & $\delta\ge3$ & tri-free & $\delta=3$ & $\delta=3$ & vertex & twin-free & tri-free\\
\midrule
8  & 2    & 0   & 2   & 1  & 0   & 0  & 0\\
9  & 5    & 0   & 5   & 1  & 0   & 0  & 0\\
10 & 17   & 0   & 16  & 2  & 0   & 0  & 0\\
11 & 42   & 0   & 37  & 2  & 0   & 0  & 1\\
12 & 124  & 4   & 103 & 8  & 4   & 4  & 2\\
13 & 378  & 38  & 286 & 18 & 36  & 11 & 13\\
14 & 1453 & 362 & 955 & 72 & 301 & 57 & 208\\
\bottomrule
\end{tabular}
\caption{Enumeration of MPGCs with $\delta\ge 3$. ``With far vertex'' counts graphs in which some
vertex of degree $3$ has a vertex at distance $3$; the last column counts $4$-critical triangle-free
graphs. Rows $n\le 13$ were obtained, with identical results, by both implementations; row $14$ by
Implementation~1 only.}\label{tab:enum}
\end{table}

As a third, fully independent check, we used the exhaustive list of minimal prime graphs on at most
$11$ vertices in the repository \cite{Plo22} accompanying \cite{HKKPR}, which was produced with
SageMath by different authors. Implementation~2 confirms that the complements of all graphs in that
list are MPGCs, and the numbers agree with ours: $1,1,3,6,12,26,55$ MPGCs on $5,\dots,11$ vertices, of
which $2,5,17,42$ on $8,\dots,11$ vertices have minimum degree at least $3$, and none of which fails to
be maximal triangle-free.

Implementation~2 additionally verified: that the Petersen graph, the Wagner graph and $H_m$
($2\le m\le7$) are twin-free MPGCs without far vertices; that $\G-e$ is not an MPGC for each of the
three edge orbits; that $G_{12}$ is an MPGC whose non-edges without common neighbors are exactly
$u_0w_1$ and $w_4t$; and that for $2\le m\le 8$, $\Gamma_m$ is a twin-free MPGC with $u_0$ as its unique
vertex of degree $3$ and $u_0w_1$ as its only non-edge without a common neighbor. These checks are
redundant with the hand proofs above and serve only as a safeguard against transcription errors.

The coverage statements of Remark~\ref{rem:coverage}, the counts following
Proposition~\ref{prop:onevertex}, and the identification of $N_{12}$ in Remark~\ref{rem:N12} were
obtained with Implementation~1; the superminimality checks with Implementation~2. Up to $14$ vertices, a degree-$3$ vertex can have up to three far vertices, and far
vertices can have degree $3,4,5$ or $6$. In all $700$ instances of a degree-$3$ vertex with far vertices
on at most $14$ vertices, the neighbors of $X$ admit no monochromatic coloring, in accordance with
Proposition~\ref{prop:far}(d). The source code and the lists of graphs (in \texttt{graph6} format) are
available from the authors.

\section{Open problems}\label{sec:open}

\begin{conjecture}
Every MPGC with a vertex $x$ of degree $3$ and a far vertex $z$ is a saturation of a seed obtained from
a $4$-critical triangle-free certificate by Theorem~\ref{thm:A4} or Theorem~\ref{thm:A3}.
\end{conjecture}

This holds for at most $13$ vertices (Remark~\ref{rem:coverage}).

\begin{question}
Classify the twin-free MPGCs of minimum degree $3$ in which the neighbors of some degree-$3$ vertex
can be colored with a single color. By Proposition~\ref{prop:far}(d), these have no far vertices at
that vertex; the Petersen and Wagner graphs are examples.
\end{question}

\begin{question}
Is the number $|\Sf(X)|$ of far vertices of a degree-$3$ vertex bounded? It reaches $3$ on $14$
vertices.
\end{question}

\begin{question}
Which $4$-critical triangle-free graphs occur as certificates? On at most $14$ vertices, most certificates
are the Gr\"otzsch graph or the Chv\'atal graph, but others occur. Is there an infinite family of
certificates satisfying (H) whose seeds have saturations with unbounded twin-free cores?
\end{question}

\begin{question}
What can be said for minimum degree $k\ge 4$? The certificate statement
(Proposition~\ref{prop:cert}) and Theorem~\ref{thm:eleven} hold for vertices of any degree, but the
local analysis does not.
\end{question}

\section*{Acknowledgments and AI statement.}
This paper originated from a summer research project in the Honors Summer Math Camp, run by Mathworks at Texas State University, in Summer 2026. The team was mentored by the author and consisted of Micah Dorton, Ethan Wu, and Elena Xiao. Inspired by \cite{ADKLZ}, the team decided to study the structure of MPGCs which have a vertex of degree 3 but none of degree 2 and came up with a preliminary draft. With the project being over and the advent of powerful AI systems, the author then used Claude Opus 5.5 to considerably strengthen the results and obtain the nice answers to our questions in this paper. The author verified all results
and takes full responsibility for the content of this paper.
He is grateful to Mathworks at Texas State University for supporting this research.

\end{document}